\documentclass[11pt]{amsart}
\usepackage{amsmath,amssymb,amsthm,hyperref}
\newtheorem{theorem}{Theorem}
\newtheorem{corollary}[theorem]{Corollary}
\newtheorem{lemma}[theorem]{Lemma}
\newtheorem{definition}[theorem]{Definition}
\newtheorem{remark}[theorem]{Remark}
\newtheorem{proposition}[theorem]{Proposition}
\newtheorem{problem}[theorem]{Problem}

\newcommand{\R}{\mathbb R}

\title[Absolute Lipschitz retractions onto $C(K)$]{Absolute Lipschitz retractions onto $C(K)$ for monotonically normal compact spaces}
\author{Leandro Candido}
\begin{document}

\begin{abstract}
We prove that $C(K)$ is a $2$-absolute Lipschitz retract for every
monotonically normal compact Hausdorff space $K$, and that the
constant $2$ is optimal whenever $K$ is infinite. This extends a
theorem of Kalton for compact metrizable spaces and establishes a
further case of a conjecture of Lindenstrauss. Following ideas
of Kalton, we use Kubiak's monotone insertion theorem to construct
a nonexpansive insertion operator for pairs of semicontinuous
functions. In particular, the result applies to every compact line.
\end{abstract}

\maketitle

\section{Introduction}

A metric space $X$ is an absolute Lipschitz retract if every
metric space containing an isometric copy of $X$ admits a
Lipschitz retraction onto that copy. If the retraction can always
be chosen with Lipschitz constant at most $\lambda$, then $X$ is
called a $\lambda$-absolute Lipschitz retract. We refer to
\cite[Chapter 1]{BenyaminiLindenstrauss} for background. For a compact Hausdorff space $K$,
we write $C(K)$ for the space of continuous real-valued functions
on $K$, with the supremum norm.

Lindenstrauss conjectured that $C(K)$ is an absolute Lipschitz
retract for every compact Hausdorff space $K$
\cite[p.~273]{Lindenstrauss1964}. He proved the conjecture for
compact metrizable $K$ and showed that, for arbitrary compact
Hausdorff $K$, the Lipschitz constant can be taken to be $2$
when the ambient metric space is obtained by adjoining finitely
many points to $C(K)$
\cite[Theorems~6(b) and~7]{Lindenstrauss1964}.

For a general metric space $X$, Benyamini and Lindenstrauss
gave a proof that the space $C_u(X)$ of bounded uniformly
continuous real-valued functions is a $20$-absolute Lipschitz
retract \cite[Theorem~1.6]{BenyaminiLindenstrauss}. When $K$ is compact and
metrizable, $C_u(K)=C(K)$. In this case, Kalton improved
the constant to $2$ \cite[Theorem~3.5]{Kalton}.

We extend Kalton's bound to monotonically normal compact spaces.

\begin{theorem}\label{main}
Let $K$ be a monotonically normal compact Hausdorff space.
Then $C(K)$ is a $2$-absolute Lipschitz retract. If $K$ is
not extremally disconnected, the constant $2$ is optimal.
\end{theorem}

Every linearly ordered space with its order topology is
monotonically normal \cite[Theorem~5.3]{HeathLutzerZenor1973}. Thus the theorem
applies to every compact line, including $[0,\kappa]$ for
every ordinal $\kappa$. Moreover, as a consequence of Rudin's
solution to Nikiel's conjecture \cite{Rudin}, we show that
the constant $2$ is optimal for every infinite monotonically
normal compact Hausdorff space.

Our proof relies on Kubiak's monotone insertion theorem
\cite{Kubiak} (see also \cite[Theorem~1.4]{GoodStares}).
Following ideas of Kalton \cite[Theorem~3.4]{Kalton}, we
construct a monotone nonexpansive insertion operator for
monotonically normal compact Hausdorff spaces. More precisely,
Kubiak's theorem provides monotone separators for disjoint
closed sets. By integrating these separators for pairs of
closed level sets, we obtain nonexpansive approximate insertion
operators that commute with the addition of constants.
An iteration yields an exact insertion operator with the same
Lipschitz bound. We then use Kalton's retraction argument
\cite[Theorem~3.5]{Kalton} to obtain a $2$-Lipschitz retraction
from $\ell_\infty(K)$ onto $C(K)$.

\section{Preliminaries}

Throughout, $K$ denotes a compact Hausdorff space. All functions
are real-valued.

\begin{definition}[{\cite[Definition~2.1]{HeathLutzerZenor1973}}]
A topological space $K$ is \emph{monotonically normal} if there is
an operator $G$ that assigns to each ordered pair $(A,B)$ of disjoint
closed subsets of $K$ an open set $G(A,B)$ such that
\begin{enumerate}
    \item[\textnormal{(a)}]
    $A\subseteq G(A,B)\subseteq\overline{G(A,B)}
    \subseteq K\setminus B$.
    \item[\textnormal{(b)}]
    If $(A',B')$ is another ordered pair of disjoint closed subsets
    of $K$ with $A\subseteq A'$ and $B'\subseteq B$, then
    $G(A,B)\subseteq G(A',B')$.
\end{enumerate}
The operator $G$ is called a \emph{monotone normality operator}
for $K$.
\end{definition}

Let $\mathcal U(K)$ and $\mathcal L(K)$ denote the sets of
bounded upper semicontinuous and bounded lower semicontinuous
functions on $K$, respectively. Put
\[
\mathcal S(K)=
\{(f,g)\in\mathcal U(K)\times\mathcal L(K):f\leq g\}.
\]
We equip $\mathcal S(K)$ with the coordinatewise order and the metric
\[
d_\infty((f,g),(f',g'))=
\max\{\|f-f'\|_\infty,\|g-g'\|_\infty\}.
\]

\begin{definition}
An \emph{insertion operator} on $K$ is a map
$\Phi\colon\mathcal S(K)\to C(K)$ satisfying $f\leq\Phi(f,g)\leq g$ 
for every $(f,g)\in\mathcal S(K)$. An insertion operator $\Phi$ is said to be \emph{monotone} if
\[
f\leq f' \quad\text{and}\quad g\leq g'
\quad\Longrightarrow\quad
\Phi(f,g)\leq\Phi(f',g')
\]
for all $(f,g),(f',g')\in\mathcal S(K)$.

Given $\lambda\geq 1$, we say that $\Phi$ is a
\emph{$\lambda$-Lipschitz insertion operator} if
\[
\|\Phi(f,g)-\Phi(f',g')\|_\infty
\leq\lambda\,d_\infty((f,g),(f',g'))
\]
for all $(f,g),(f',g')\in\mathcal S(K)$.
A $1$-Lipschitz insertion operator is called
\emph{nonexpansive}.
\end{definition}

The following theorem of Kubiak plays a central role in our proof.

\begin{theorem}[Kubiak {\cite{Kubiak}},
see also {\cite[Theorem~1.4]{GoodStares}}]\label{Kubiak}
A compact Hausdorff space $K$ is monotonically normal
if and only if it admits a monotone insertion operator.
\end{theorem}

\section{Main Results}

The proof of the next lemma follows Kalton's argument in
\cite[Theorem~3.5]{Kalton}.

\begin{lemma}\label{insertionALR}
Let $K$ be a compact Hausdorff space admitting a
$\lambda$-Lipschitz insertion operator.
Then $C(K)$ is a $2\lambda$-absolute Lipschitz retract.
\end{lemma}

\begin{proof}
By \cite[Lemma~1.1 and Proposition~1.2]{BenyaminiLindenstrauss},
it suffices to construct a $2\lambda$-Lipschitz retraction from
$\ell_\infty(K)$ onto $C(K)$. Let
$\Theta\colon\mathcal S(K)\to C(K)$ be a
$\lambda$-Lipschitz insertion operator.

Define $L\colon\ell_\infty(K)\to\mathcal L(K)$ and
$U\colon\ell_\infty(K)\to\mathcal U(K)$ by
\[
Lf(x)=\sup_{V\ni x}\inf_{y\in V}f(y),
\qquad
Uf(x)=\inf_{V\ni x}\sup_{y\in V}f(y),
\]
where $V$ ranges over the open neighborhoods of $x$.
The neighborhood formulas give lower semicontinuity of $Lf$
and upper semicontinuity of $Uf$. Since taking infima and 
suprema over fixed sets is nonexpansive
with respect to the supremum norm, both operators are
$1$-Lipschitz. They satisfy
$Lf\le f\le Uf$ for every $f\in\ell_\infty(K)$ and fix every
element of $C(K)$.

Given $f\in\ell_\infty(K)$, let $d_f=\operatorname{dist}(f,C(K))$.
For any $g\in C(K)$, the preceding properties give
\[
Uf\le g+\|f-g\|_\infty,\qquad Lf\ge g-\|f-g\|_\infty.
\]
Taking the difference and then the infimum over $g$ yields
$Uf-Lf\le 2d_f$. Thus
\[
R(f)=\Theta(Uf-d_f,Lf+d_f)
\]
is well defined. The distance function $f\mapsto d_f$ is
$1$-Lipschitz. Each coordinate of the pair is therefore
$2$-Lipschitz, and $R$ is $2\lambda$-Lipschitz since
$\Theta$ is $\lambda$-Lipschitz.
For $h\in C(K)$, we have $d_h=0$ and $Uh=Lh=h$.
The insertion inequality therefore gives $R(h)=\Theta(h,h)=h$.
\end{proof}

We now establish a nonexpansive version of Kubiak's
monotone insertion theorem, extending
\cite[Theorem~3.4]{Kalton} to monotonically normal
compact spaces.
\begin{theorem}\label{nonexpansiveinsertion}
A compact Hausdorff space $K$ is monotonically normal
if and only if it admits a monotone nonexpansive
insertion operator.
\end{theorem}

\begin{proof}
The sufficiency follows immediately from
Theorem~\ref{Kubiak}.

Conversely, suppose that $K$ is monotonically normal.
By Theorem~\ref{Kubiak}, there exists a monotone insertion
operator $\Phi\colon\mathcal S(K)\to C(K)$.
For a pair $(A,B)$ of disjoint closed subsets of $K$, define
\[
\varphi(A,B)=\Phi(\mathbf 1_A,1-\mathbf 1_B).
\]
The first indicator is upper semicontinuous and the second entry is
lower semicontinuous. Since $A\cap B=\varnothing$, we have
$\mathbf 1_A\le 1-\mathbf 1_B$.
Thus $\varphi(A,B)$ is continuous, takes values in $[0,1]$,
equals $1$ on $A$, and equals $0$ on $B$. For another pair
$(A',B')$ of disjoint closed sets, the monotonicity of $\Phi$ gives
\[
A\subseteq A',\quad B'\subseteq B
\quad\Longrightarrow\quad \varphi(A,B)\le \varphi(A',B').
\tag{1}\label{eq:separate}
\]

Let $\varepsilon>0$ and $(f,g)\in\mathcal S(K)$ be arbitrary.
For $t\in\R$, set
\[
A_t(f)=\{x\in K:f(x)\ge t+\varepsilon\},\quad
B_t(g)=\{x\in K:g(x)\le t-\varepsilon\},
\]
and $q_t=\varphi(A_t(f),B_t(g))$. The sets $A_t(f)$ and
$B_t(g)$ are closed by semicontinuity. Their intersection is
empty because $f\le g$ and $\varepsilon>0$. Define
\[
T_\varepsilon(f,g)(x)=
\int_{\R}\bigl(q_t(x)-\mathbf 1_{(-\infty,0)}(t)\bigr)\,dt.
\tag{2}\label{eq:integral}
\]

Let $M=\max\{\|f\|_\infty,\|g\|_\infty\}+\varepsilon$.
If $t<-M$, then $A_t(f)=K$, so $q_t\equiv1$.
If $t>M$, then $B_t(g)=K$, so $q_t\equiv0$.
Thus the integrand in \eqref{eq:integral} vanishes outside
$[-M,M]$ for every $x\in K$.

We claim that $T_\varepsilon(f,g)$ is continuous. For each $n$,
choose a partition $P_n=\{-M=t_0<\cdots<t_m=M\}$ of $[-M,M]$
with mesh at most $2^{-n}$. For fixed $x\in K$, the function
$t\mapsto q_t(x)$ is nonincreasing by \eqref{eq:separate}.
The upper and lower Riemann sums $U_n(x)$ and $L_n(x)$
therefore satisfy
\begin{align*}
|U_n(x)-L_n(x)|
&\leq \frac{1}{2^n}\sum_{j=1}^{m}
\bigl(q_{t_{j-1}}(x)-q_{t_j}(x)\bigr)\\
&=\frac{1}{2^n}\bigl(q_{-M}(x)-q_M(x)\bigr)
\le \frac{1}{2^n}.
\end{align*}
Hence these sums converge uniformly in $x$ to the integral
of $q_t(x)$ over $[-M,M]$. Since $U_n$ and $L_n$ are
continuous and
\[
T_\varepsilon(f,g)(x)=\int_{-M}^M q_t(x)\,dt-M,
\]
it follows that $T_\varepsilon(f,g)$ is continuous.

Fix $x\in K$ and put $a=f(x)-\varepsilon$ and $b=g(x)+\varepsilon$.
Then $q_t(x)=1$ for $t\le a$ and $q_t(x)=0$ for $t\ge b$. Since
$0\le q_t(x)\le1$, we have
\[
\mathbf 1_{(-\infty,a)}(t)\le q_t(x)
\le\mathbf 1_{(-\infty,b)}(t).
\]
Subtracting $\mathbf 1_{(-\infty,0)}(t)$ and integrating, we obtain
\[
f-\varepsilon\le T_\varepsilon(f,g)\le g+\varepsilon.
\tag{3}\label{eq:approx}
\]
Here we used the identity
\[
\int_{\R}\bigl(\mathbf 1_{(-\infty,u)}(t)
-\mathbf 1_{(-\infty,0)}(t)\bigr)\,dt=u.
\]

If $f\le f'$ and $g\le g'$, then, for each $t\in\R$, we have
$A_t(f)\subseteq A_t(f')$ and $B_t(g')\subseteq B_t(g)$.
Hence $T_\varepsilon(f,g)\leq T_\varepsilon(f',g')$
by \eqref{eq:separate}.

For $c\in\R$, write $q_t^{f,g}$ to indicate the input pair.
The definitions of the level sets give
$q_t^{f+c,g+c}=q_{t-c}^{f,g}$.
Changing variables in \eqref{eq:integral} gives
\[
T_\varepsilon(f+c,g+c)-T_\varepsilon(f,g)
=\int_{\R}\bigl(\mathbf 1_{(-\infty,0)}(s)
-\mathbf 1_{(-\infty,-c)}(s)\bigr)\,ds
=c.
\tag{4}\label{eq:equivariance}
\]
If $\delta=d_\infty((f,g),(f',g'))$, then
\[
(f-\delta,g-\delta)\le(f',g')\le(f+\delta,g+\delta).
\]
Since $T_\varepsilon$ is monotone, \eqref{eq:equivariance} yields
\[
\|T_\varepsilon(f,g)-T_\varepsilon(f',g')\|_\infty\le\delta.
\]

Set $\varepsilon_n=2^{-n}$ for $n\ge0$ and
$h_0=T_{\varepsilon_0}(f,g)$. Given $h_n$ with
$f-\varepsilon_n\le h_n\le g+\varepsilon_n$, define
\[
a_n=\max\{f,h_n-\varepsilon_n\},\qquad
b_n=\min\{g,h_n+\varepsilon_n\}.
\]
The function $a_n$ is upper semicontinuous and $b_n$ is lower
semicontinuous. We have $a_n\le b_n$ because
$f\le g$, $f\le h_n+\varepsilon_n$, and $h_n-\varepsilon_n\le g$.
We may therefore set $h_{n+1}=T_{\varepsilon_{n+1}}(a_n,b_n)$.
By \eqref{eq:approx},
\[
a_n-\varepsilon_{n+1}\le h_{n+1}\le b_n+\varepsilon_{n+1}.
\]
Since $a_n\ge f$ and $b_n\le g$, this gives
$f-\varepsilon_{n+1}\le h_{n+1}\le g+\varepsilon_{n+1}$.
The same estimate, using $a_n\ge h_n-\varepsilon_n$ and
$b_n\le h_n+\varepsilon_n$, gives
\[
\|h_{n+1}-h_n\|_\infty\le\varepsilon_n+\varepsilon_{n+1}.
\]
Since $\sum_{n=0}^{\infty}(\varepsilon_n+\varepsilon_{n+1})<\infty$,
the sequence $(h_n)$ is Cauchy in $C(K)$. Define
$\Theta\colon\mathcal S(K)\to C(K)$ by
\[
\Theta(f,g)=\lim_{n\to\infty}h_n,
\]
where the limit is taken in the supremum norm. Passing to the limit in
$f-\varepsilon_n\leq h_n\leq g+\varepsilon_n$ gives
$f\leq\Theta(f,g)\leq g$.

The map $(f,g)\mapsto h_0$ is monotone and $1$-Lipschitz.
If $(f,g)\mapsto h_n$ is monotone and $1$-Lipschitz, then
so is $(f,g)\mapsto(a_n,b_n)$, since maximum and minimum
preserve the coordinatewise order and are nonexpansive in
the supremum norm. Composing with $T_{\varepsilon_{n+1}}$
shows that $(f,g)\mapsto h_{n+1}$ is also monotone and
$1$-Lipschitz. Passing to the limit, we conclude that
$\Theta$ is a monotone nonexpansive insertion operator.
\end{proof}

We are now ready to prove our main result.

\begin{proof}[Proof of Theorem~\ref{main}]
By Theorem~\ref{nonexpansiveinsertion}, $K$ admits a
nonexpansive insertion operator. It follows from
Lemma~\ref{insertionALR} that $C(K)$ is a $2$-absolute
Lipschitz retract.

To prove optimality, suppose that $K$ is not extremally
disconnected. Choose an open set $U\subseteq K$ whose closure
is not open, and put $V=K\setminus\overline{U}$. Then
$\overline{U}\cap\overline{V}\neq\varnothing$.
Set $u=\mathbf 1_U-\mathbf 1_V\in\ell_\infty(K)$ and let
$Q\colon\ell_\infty(K)\to C(K)$ be a
$\lambda$-Lipschitz retraction.

For each $x\in U$, normality of $K$ gives a continuous
function $v_x\colon K\to[0,2]$ that equals $2$ at $x$
and vanishes on $K\setminus U$. Since
$\|u-v_x\|_\infty=1$ and $Q(v_x)=v_x$, we have
$Q(u)(x)\geq 2-\lambda$. Applying the same argument to
$-u$ and the open set $V$, with the retraction
$w\mapsto -Q(-w)$, gives
$Q(u)(y)\leq -(2-\lambda)$ for every $y\in V$.
Choose $x_0\in\overline U\cap\overline V$.
By continuity of $Q(u)$, the lower bound on $U$ and
the upper bound on $V$ both extend to $x_0$, giving
\[
2-\lambda\leq Q(u)(x_0)\leq\lambda-2,
\]
which implies $\lambda\geq 2$.
\end{proof}

As a consequence of Rudin's solution to Nikiel's conjecture,
we obtain the following sharper formulation of
Theorem~\ref{main}.

\begin{corollary}\label{optimalconstant}
Let $K$ be an infinite monotonically normal compact Hausdorff
space. Then the optimal absolute Lipschitz retraction constant
of $C(K)$ is $2$.
\end{corollary}

\begin{proof}
By Rudin's solution to Nikiel's conjecture \cite{Rudin},
there exist a compact line $L$ and a continuous surjection
$\pi\colon L\to K$. Choose a sequence $(x_n)_n$ in $L$ such
that the points $\pi(x_n)$ are pairwise distinct.
Every sequence in a linearly ordered set admits a monotone
subsequence, and every monotone sequence in a compact line
converges. Hence $(x_n)_n$ admits a convergent subsequence. 
Its image under $\pi$ is therefore
a nontrivial convergent sequence in $K$.

Since extremally disconnected Hausdorff spaces contain no
nontrivial convergent sequences
\cite[Exercise~15G.3]{Willard}, $K$ is not extremally
disconnected. The conclusion follows from
Theorem~\ref{main}.
\end{proof}

\begin{remark}
In particular, for every infinite ordinal $\kappa$, the
optimal absolute Lipschitz retraction constant of
$C([0,\kappa])$ is $2$. For finite $\kappa$, the optimal
constant is $1$, since $C([0,\kappa])$ is isometric to
$\ell_\infty^{\kappa+1}$.
\end{remark}

\section{Further results and an open problem}

We first observe that the existence of Lipschitz insertion
operators is preserved under finite closed unions.

\begin{proposition}\label{finiteunion}
Let $K=A\cup B$, where $A$ and $B$ are closed subsets of $K$
admitting $\lambda_A$-Lipschitz and $\lambda_B$-Lipschitz
insertion operators, respectively. Then $K$ admits a
$\lambda_A\lambda_B$-Lipschitz insertion operator.
\end{proposition}

\begin{proof}
Let $\Phi_A$ and $\Phi_B$ be the corresponding insertion
operators and put $D=A\cap B$. Given $(f,g)\in\mathcal S(K)$,
let
\[
h_A=\Phi_A(f|_A,g|_A).
\]
Define $u,v\colon B\to\R$ by
\[
u(x)=
\begin{cases}
h_A(x), & x\in D,\\
f(x), & x\in B\setminus D,
\end{cases}
\qquad
v(x)=
\begin{cases}
h_A(x), & x\in D,\\
g(x), & x\in B\setminus D.
\end{cases}
\]
Since $f|_A\leq h_A\leq g|_A$, for every $t\in\R$ we have
\[
\{x\in B:u(x)\geq t\}
=\{x\in B:f(x)\geq t\}\cup\{x\in D:h_A(x)\geq t\}.
\]
As $D$ is closed in $B$ and $h_A$ is continuous, it follows
that $u$ is upper semicontinuous. Similarly, $v$ is lower
semicontinuous. Moreover, $u\leq v$. Hence we may
define
\[
h_B=\Phi_B(u,v).
\]
Since $u=v=h_A$ on $D$, we have $h_A|_D=h_B|_D$.
Thus the function $\Phi(f,g)$ defined by
\[
\Phi(f,g)(x)=
\begin{cases}
h_A(x), & x\in A,\\
h_B(x), & x\in B
\end{cases}
\]
is continuous and satisfies $f\leq\Phi(f,g)\leq g$.

Given $(f',g')\in\mathcal S(K)$, denote the corresponding
functions by $h'_A,h'_B,u'$ and $v'$, and put
$\delta=d_\infty((f,g),(f',g'))$. Then
\[
\|h_A-h'_A\|_\infty\leq\lambda_A\delta
\]
and consequently
\[
d_\infty((u,v),(u',v'))\leq\lambda_A\delta.
\]
It follows that
\[
\|h_B-h'_B\|_\infty
\leq\lambda_A\lambda_B\delta,
\]
which completes the proof.
\end{proof}

In particular, by induction and Lemma~\ref{insertionALR},
if $K$ is the union of finitely many closed subsets, each
admitting a nonexpansive insertion operator, then $K$
admits a nonexpansive insertion operator and $C(K)$ is
a $2$-absolute Lipschitz retract.

If the interiors of the closed subsets cover $K$, the
existence of Lipschitz insertion operators can be replaced
by the absolute Lipschitz retract property of the
corresponding spaces of continuous functions.

\begin{proposition}\label{localALR}
Let $K_1,\ldots,K_n$ be closed subsets of $K$ such that $K=\bigcup_{i=1}^n\operatorname{int}_K K_i$.
Suppose that $C(K_i)$ is a $\lambda_i$-absolute Lipschitz
retract for every $i=1,\ldots,n$. Then $C(K)$ is a
$\lambda$-absolute Lipschitz retract, where $\lambda=\max_{1\leq i\leq n}\lambda_i$.
\end{proposition}
\begin{proof}
Let $\varphi_1,\ldots,\varphi_n$ be a partition of unity
subordinate to the open cover
$\{\operatorname{int}_K K_i:1\leq i\leq n\}$. For each $i$, let
$R_i\colon\ell_\infty(K_i)\to C(K_i)$
be a $\lambda_i$-Lipschitz retraction. Define
$R\colon\ell_\infty(K)\to C(K)$ by
\[
R(f)=\sum_{i=1}^n\varphi_i R_i(f|_{K_i}),
\]
where each summand is extended by zero outside $K_i$.
Since $\operatorname{supp}\varphi_i\subseteq
\operatorname{int}_K K_i$, each summand is continuous.
Clearly, $R(f)=f$ whenever $f\in C(K)$.

Finally, for $f,g\in\ell_\infty(K)$ and $x\in K$, we have
\begin{align*}
|R(f)(x)-R(g)(x)|
&\leq\sum_{i=1}^n\varphi_i(x)\lambda_i
\|f-g\|_\infty\leq\lambda\|f-g\|_\infty.
\end{align*}
Thus $R$ is a $\lambda$-Lipschitz retraction, which
completes the proof.
\end{proof}

It is natural to ask whether the assumption on the
interiors in Proposition~\ref{localALR} can be dropped,
even in the case of two closed subsets.

\begin{problem}
Let $K=A\cup B$, where $A$ and $B$ are closed subsets
of $K$. Suppose that both $C(A)$ and $C(B)$ are absolute
Lipschitz retracts. Is $C(K)$ necessarily an absolute
Lipschitz retract?
\end{problem}

Our final observation shows that the converse of
Lemma~\ref{insertionALR} fails even when $C(K)$ is a
$1$-absolute Lipschitz retract.

\begin{proposition}
The Stone--\v{C}ech compactification $\beta\mathbb N$
does not admit a Lipschitz insertion operator.
\end{proposition}

\begin{proof}
Suppose that $\Phi$ is a $\lambda$-Lipschitz insertion
operator on $\beta\mathbb N$ and put
$F=\beta\mathbb N\setminus\mathbb N$.
For every $f\in C(F)$, define
\[
u_f(x)=
\begin{cases}
f(x), & x\in F,\\
-\|f\|_\infty, & x\notin F,
\end{cases}
\qquad
v_f(x)=
\begin{cases}
f(x), & x\in F,\\
\|f\|_\infty, & x\notin F.
\end{cases}
\]
Since $F$ is closed, $u_f$ is upper semicontinuous
and $v_f$ is lower semicontinuous. Clearly, $u_f\leq v_f$.
Thus we may define
\[
E(f)=\Phi(u_f,v_f).
\]
Since $E(f)|_F=f$ and
\[
d_\infty((u_f,v_f),(u_g,v_g))=\|f-g\|_\infty,
\]
we obtain
\[
\|f-g\|_\infty\leq
\|E(f)-E(g)\|_\infty\leq
\lambda\|f-g\|_\infty
\]
for all $f,g\in C(F)$.

Consequently, $C(F)$ admits a bi-Lipschitz embedding
into $C(\beta\mathbb N)$. Since $C(F)$ is isometric to
$\ell_\infty/c_0$ and $C(\beta\mathbb N)$ is isometric
to $\ell_\infty$, this contradicts
\cite[Theorem~4.2]{Kalton2011}.
\end{proof}

\section*{Use of generative AI}

The author used ChatGPT (OpenAI) to assist in the development
of the proof of the main theorem. The author had initially
been investigating the special case of $C([0,\omega_1])$.
ChatGPT suggested applying Kubiak's monotone insertion
theorem, which the author had not previously encountered.
This suggestion provided the key ingredient for the proof
in the more general setting. The tool was also used to
discuss further results and to assist in the revision
of the manuscript.

\section*{Funding}

This research was supported by the Funda\c{c}\~ao de Amparo \`a Pesquisa do Estado de S\~ao Paulo (FAPESP), Grant No.~2023/12916-1.


\begin{thebibliography}{9}

\bibitem{BenyaminiLindenstrauss}
Y.~Benyamini and J.~Lindenstrauss,
\emph{Geometric nonlinear functional analysis. Vol.~1},
American Mathematical Society Colloquium Publications, vol.~48,
American Mathematical Society, Providence, RI, 2000.
\href{https://doi.org/10.1090/coll/048}{DOI}.

\bibitem{GoodStares}
C.~Good and I.~Stares,
\emph{Monotone insertion of continuous functions},
Topology Appl. \textbf{108} (2000), 91--104.

\bibitem{HeathLutzerZenor1973}
R.~W.~Heath, D.~J.~Lutzer, and P.~L.~Zenor,
\emph{Monotonically normal spaces},
Trans. Amer. Math. Soc. \textbf{178} (1973), 481--493.
\href{https://doi.org/10.1090/S0002-9947-1973-0372826-2}{DOI}.

\bibitem{Kalton}
N.~J.~Kalton,
\emph{Extending Lipschitz maps into $C(K)$-spaces},
Israel J. Math. \textbf{162} (2007), 275--315.
\href{https://doi.org/10.1007/s11856-007-0099-2}{DOI}.


\bibitem{Kalton2011}
N.~J.~Kalton,
\emph{Lipschitz and uniform embeddings into $\ell_\infty$},
Fund. Math. \textbf{212} (2011), 53--69.
\href{https://doi.org/10.4064/fm212-1-4}{DOI}.


\bibitem{Kubiak}
T.~Kubiak,
\emph{Monotone insertion of continuous functions},
Questions Answers Gen. Topology \textbf{11} (1993), 51--59.

\bibitem{Lindenstrauss1964}
J.~Lindenstrauss,
\emph{On nonlinear projections in Banach spaces},
Michigan Math. J. \textbf{11} (1964), 263--287.

\bibitem{Rudin}
M.~E.~Rudin,
\emph{Nikiel's conjecture},
Topology Appl. \textbf{116} (2001), 305--331.
\href{https://doi.org/10.1016/S0166-8641(01)00218-8}{DOI}.

\bibitem{Willard}
S.~Willard,
\emph{General Topology},
Addison-Wesley, Reading, MA, 1970.

\end{thebibliography}
\end{document}